\documentclass[pdflatex,sn-basic]{sn-jnl}

\usepackage{graphicx}
\usepackage{amsmath,amssymb,amsfonts}
\usepackage{amsthm}
\usepackage{xcolor}
\usepackage{booktabs}
\usepackage{multirow}
\usepackage{array}
\usepackage{url}

\theoremstyle{thmstyleone}
\newtheorem{theorem}{Theorem}
\newtheorem{proposition}{Proposition}
\newtheorem{corollary}{Corollary}
\theoremstyle{thmstyletwo}
\newtheorem{remark}{Remark}
\theoremstyle{thmstylethree}

\newcommand{\Pmin}{P_{\min}}
\newcommand{\Pmax}{P_{\max}}
\newcommand{\xI}{x_{I}}

\begin{document}

\title[Optimal dynamic pricing under price bounds and penetration constraints]{Optimal Dynamic Pricing under Price Bounds and Market Penetration Constraints: A Bass Diffusion Approach}

\author*[1]{\fnm{Achraf} \sur{Bouhmady}}\email{bouhmadiachraf@gmail.com}
\author[1]{\fnm{Nadia} \sur{Raissi}}
\author[2]{\fnm{Mustapha} \sur{Serhani}}

\affil*[1]{\orgdiv{ANLIMAD Team, LAMA Laboratory}, \orgname{Mohammed V University in Rabat}, \orgaddress{\city{Rabat}, \country{Morocco}}}
\affil[2]{\orgdiv{TSI Team, TSAN Laboratory, Faculty of SJES}, \orgname{Moulay Ismail University of Meknes}, \orgaddress{\city{Meknes}, \country{Morocco}}}

\abstract{We study how a monopolist should price a new durable product over its life cycle when the price must stay inside a band $[\Pmin,\Pmax]$, set by a regulator or by market convention, and cumulative sales must reach a minimum market penetration $x(T)\ge\eta N$. Demand follows the Bass diffusion model with an exponential price response. We derive the closed-form diffusion path at a constant price and an explicit feasibility threshold for the target, prove that an optimal price path exists, and characterize it through the Pontryagin maximum principle. Because the Hamiltonian is constant along extremals, the necessary conditions are also sufficient, and the optimal price takes a feedback form in which it depends on cumulative sales only through the Bass adoption rate. Our main structural result follows: the optimal price is nondecreasing until cumulative sales reach the Bass inflection level and nonincreasing afterwards. Every optimal policy is therefore a sub-sequence of floor, rising price, ceiling, falling price and floor, and a price cut before the inflection point is never optimal. In a numerical illustration calibrated on quarterly iPhone sales, charging the ceiling throughout cannot meet a 50\% penetration target. The optimal policy starts at the floor, raises the price continuously and ends at the ceiling. It earns 9.6\% more than the best feasible constant price, and a single price increase from floor to ceiling achieves 99.8\% of the optimal profit. The target costs 8.4\% of the profit and the ceiling 0.11\%.}



\maketitle

\section{Introduction}\label{sec:intro}

Firms that sell technology products face short life cycles and must recover their development costs within a limited window. Price regulation narrows the room they have to do so. In emerging markets and developing economies, governments frequently regulate the prices of essential goods such as food, energy and medicines \citep{Bardey2021,BerezvaiHelfrich2024,Murphy2019,Guenette2020}. In advanced economies, price controls are more common in services such as telecommunications \citep{FacanhaResende2004}. Price caps also arise in markets with asymmetric information and adverse selection \citep{Dosis2022}, and a firm may impose limits on its own prices to protect the positioning of a product line. In all these situations the firm does not choose its price freely: it chooses a price path inside an interval $[\Pmin,\Pmax]$ whose limits it does not control. Firms are also frequently held to adoption or volume objectives, such as a market-share commitment made to a regulator, a coverage obligation attached to a licence, or an installed-base target set by management, which take the form of a minimum level of cumulative sales by a given date.

The dynamic pricing literature built on the \citet{Bass1969} diffusion model has shown that the optimal price of a new durable product depends on how strongly current sales stimulate future sales through word of mouth and on how fast the market saturates \citep{RobinsonLakhani1975,DolanJeuland1981,Kalish1983,KrishnanBassJain1999}. These studies treat the price as unconstrained, or constrained only to be positive, and they do not impose a penetration requirement. When a ceiling or a floor applies and the firm must also reach a given penetration, the unconstrained theory does not say when the band binds, which shapes the optimal price path can take, or how much profit the band and the target cost.

We study this problem for a monopolist whose sales follow the Bass model with an exponential price response, and who must sell at least a fraction $\eta$ of the market potential $N$ by the end of the life cycle. The adoption dynamic is the classical price-dependent Bass equation of \citet{RobinsonLakhani1975}. The novelty lies in the combination of a price band with a terminal penetration constraint, and in the analytical results that this combination still allows.

The paper makes three contributions. First, it gives a complete analytical treatment of the price-dependent Bass model under a price band. At a constant price the adoption equation reduces to a logistic equation in a shifted variable and admits a closed-form solution. The adoption curve has an interior inflection point if and only if $\beta>\alpha$ and the initial installed base lies below the inflection level (Proposition~\ref{prop:closed}), and the closed form yields an explicit horizon $T_\eta(P)$ that decides whether the target is attainable (Proposition~\ref{prop:feas}).

Second, it characterizes the optimal price path. We establish existence through the Filippov--Cesari theorem (Proposition~\ref{prop:exist}), show that the problem is normal whenever the target is strictly feasible, and prove that the optimal price is the static monopoly price corrected by the costate and projected onto the band, $u^*=\min\{\Pmax,\max\{\Pmin,1/\gamma+C-\lambda\}\}$ (Theorem~\ref{thm:pmp}). A sufficiency condition certifies global optimality (Theorem~\ref{thm:suff}), and because the problem is autonomous the Hamiltonian is constant along extremals, which makes this condition automatic: every extremal is a global optimum (Proposition~\ref{prop:H} and Corollary~\ref{cor:nec-suff}). The same constant gives the optimal price in feedback form, as an explicit function of cumulative sales determined by a single scalar (Proposition~\ref{prop:feedback}). Our main structural result, Theorem~\ref{thm:unimodal}, shows that the optimal price is unimodal in time: it is nondecreasing as long as cumulative sales are below the Bass inflection level $\xI=N(\beta-\alpha)/(2\beta)$ and nonincreasing afterwards, for any band and any target, and on interior arcs it moves at the explicit rate $\dot u^*=e^{-\gamma u^*}g'(x^*)/\gamma$. As a consequence (Corollary~\ref{cor:regimes}), every optimal policy is a sub-sequence of five regimes, namely floor, rising price, ceiling, falling price and floor, and a price cut before the inflection point is never optimal. We also characterize end-of-life pricing (Proposition~\ref{prop:end}) and give a condition under which the ceiling binds over the whole life cycle (Corollary~\ref{cor:ceiling}).

Third, it illustrates these results on a model calibrated to Apple iPhone sales. With the calibrated parameters the ceiling cannot be charged throughout, because it would miss the penetration target. The optimal policy has three phases, the floor, a rising interior price and the ceiling, and it earns about 10\% more than the best feasible constant price. We report how the policy and the profit respond to the penetration target $\eta$, to the price coefficient $\gamma$, which the data do not identify, to the diffusion coefficients and to the level of the ceiling. Every solution is computed by three independent methods and checked against the conditions of Theorems~\ref{thm:suff} and~\ref{thm:unimodal}. The code and data that reproduce all results are publicly available (see the Declarations).

The paper is organized as follows. Section~\ref{sec:lit} reviews the literature. Section~\ref{sec:model} presents the model and Section~\ref{sec:ocp} states the control problem and its basic properties. Section~\ref{sec:opt} derives the optimal pricing policy and its structure, and Section~\ref{sec:cs} gives the comparative statics of the diffusion. Section~\ref{sec:num} reports the numerical illustration, Section~\ref{sec:impl} discusses implications and Section~\ref{sec:concl} concludes.

\section{Literature review}\label{sec:lit}

The \citet{Bass1969} model distinguishes innovators, who adopt independently of earlier buyers, from imitators, whose adoption is driven by the number of previous adopters. It remains the reference model of new-product diffusion \citep{MahajanMullerBass1995,MeadeIslam2006,Bass2004}. \citet{BassKrishnanJain1994} extended it to the Generalized Bass Model, in which marketing variables such as price shift the timing of adoption without changing the shape of the curve, and \citet{Horsky1990} built price and income into the adoption decision itself.

\citet{RobinsonLakhani1975} were the first to use a price-dependent Bass equation as the state equation of a pricing problem. Their numerical results showed that static pricing is far from optimal when word of mouth is strong, and that a low introductory price followed by increases can raise profit. \citet{DolanJeuland1981} combined diffusion with experience-curve costs and showed that the shape of the optimal price path (skimming or penetration) depends on the strength of the diffusion effect, and \citet{Kalish1983} characterized the optimal monopoly price path for a general class of demand functions with diffusion and learning effects; in the absence of cost learning and discounting, the price tends to rise while the diffusion effect dominates and to fall once saturation dominates. \citet{ThompsonTeng1984} extended the analysis to oligopoly with joint pricing and advertising decisions, and \citet{KrishnanBassJain1999} derived the optimal price path under the Generalized Bass Model. \citet{Shen2014} add supply constraints to a price-dependent Bass model and jointly optimize pricing, production and inventory; they find that optimal demand is typically unimodal, while pricing becomes more complex under capacity limits. Dynamic pricing with demand learning is surveyed by \citet{denBoer2015}.

More recent work has extended these models in several directions. \citet{CosgunerSeetharaman2022} derive dynamic prices from a utility-based generalization of the Bass model, and \citet{ZhangAhnUichanco2022} price a new product while learning the parameters of a stochastic version of the Generalized Bass Model. \citet{Lotfi2024} show that whether price skimming is optimal for technology products depends on the rate of repeat purchases, which is directly relevant to the iPhone illustration of Section~\ref{sec:num}. \citet{Wang2026} solve a continuous-time pricing problem in which market segments learn product quality from earlier buyers and exert heterogeneous social influence on one another.

A separate literature studies the effects of price controls, mainly from an empirical or welfare perspective \citep{Bardey2021,BerezvaiHelfrich2024,Murphy2019}. These studies take the firm's pricing as given or static. To our knowledge, the dynamic pricing models above do not impose an exogenous price band or a terminal penetration requirement, and the regulation literature does not model the diffusion of a new product over its life cycle. Relative to both strands, this paper combines a Bass-type adoption equation in which price enters the adoption rate exponentially with an exogenous price band $[\Pmin,\Pmax]$ and a terminal penetration constraint $x(T)\ge\eta N$. It characterizes analytically when the optimal price lies at the floor, at an interior value or at the ceiling, and it shows that the rise-then-fall shape of the unconstrained price path survives the band and the target, with the turning point located exactly at the Bass inflection level (Theorem~\ref{thm:unimodal}).

\section{Mathematical model}\label{sec:model}

\subsection{Diffusion dynamics}

Let $F(t)$ be the probability that a given potential buyer has adopted the product by time $t$, with density $f(t)=F'(t)$. \citet{Bass1969} assumes that the conditional probability of adoption at time $t$, given no adoption before $t$, is linear in the fraction of earlier adopters:
\begin{equation}\label{eq:bass-hazard}
\frac{f(t)}{1-F(t)}=\alpha+\beta F(t),
\end{equation}
where $\alpha>0$ is the coefficient of innovation (external influence such as advertising) and $\beta>0$ is the coefficient of imitation (word of mouth). Let $N$ be the market potential and $x(t)=NF(t)$ the cumulative number of units sold by time $t$. Multiplying \eqref{eq:bass-hazard} by $N(1-F)$ gives
\begin{equation}\label{eq:bass}
\dot x(t)=\Bigl(\alpha+\beta\frac{x(t)}{N}\Bigr)\bigl(N-x(t)\bigr),
\end{equation}
where the first term, $\alpha(N-x)$, is adoption driven by external influence and the second, $\beta(x/N)(N-x)$, is adoption driven by previous adopters. We distinguish throughout between the cumulative sales $x(t)$ and the sales rate $Q(t)=\dot x(t)$.

\subsection{Price-dependent diffusion}

Following \citet{RobinsonLakhani1975}, the price $u(t)$ scales the adoption rate multiplicatively:
\begin{equation}\label{eq:state}
\dot x(t)=Q\bigl(x(t),u(t)\bigr)=e^{-\gamma u(t)}g\bigl(x(t)\bigr),\qquad g(x)=\Bigl(\alpha+\beta\frac{x}{N}\Bigr)(N-x),\qquad x(0)=x_0,
\end{equation}
where $\gamma>0$ measures price sensitivity and $0\le x_0<N$. The price elasticity of the sales rate is $\zeta=(\partial Q/\partial u)(u/Q)=-\gamma u$, so demand becomes more elastic as the price rises. Expanding $g$,
\begin{equation}\label{eq:g}
g(x)=\alpha N+(\beta-\alpha)x-\frac{\beta}{N}x^2,\qquad g'(x)=(\beta-\alpha)-\frac{2\beta}{N}x .
\end{equation}
The function $g$ is strictly concave, positive for $0\le x<N$ and zero at $x=N$. Its maximum is attained at the \emph{inflection level}
\begin{equation}\label{eq:xI}
\xI=\frac{N(\beta-\alpha)}{2\beta},
\end{equation}
with $g'(x)>0$ for $x<\xI$ and $g'(x)<0$ for $x>\xI$; $\xI\in(0,N)$ if and only if $\beta>\alpha$.

\subsection{Constraints}

The price must stay inside the band
\begin{equation}\label{eq:band}
u(t)\in U=[\Pmin,\Pmax],\qquad t\in[0,T],
\end{equation}
where $\Pmax$ is a ceiling set by a regulator or by market convention and $\Pmin$ is a floor. The firm also commits to a minimum market penetration at the end of the life cycle:
\begin{equation}\label{eq:target}
x(T)\ge \eta N,\qquad x_0/N<\eta<1.
\end{equation}
The case $\eta=1/2$, half of the market potential, is the base case of Section~\ref{sec:num}; Section~\ref{sec:num-eta} studies other values. The upper bound $x(T)\le N$ holds automatically (Proposition~\ref{prop:wellposed}) and is not a constraint.

\subsection{Assumptions}

\begin{description}
\item[H0 ($\beta>\alpha$).] Imitation dominates innovation. By \eqref{eq:xI}, this is the condition under which the inflection level $\xI$ lies inside $(0,N)$; together with $x_0<\xI$ it is the condition for an S-shaped adoption curve (Proposition~\ref{prop:closed}). Empirical diffusion studies report $\beta>\alpha$ for most durable products \citep{MahajanMullerBass1995}.
\item[H1 ($\Pmin>C$).] The floor exceeds the unit cost $C>0$, so every admissible price has a positive margin.
\item[H2 ($\Pmax<2/\gamma+C$).] Since
\[
\frac{d^2}{du^2}\Bigl[e^{-\gamma u}(u-C)\Bigr]=\gamma e^{-\gamma u}\bigl[\gamma(u-C)-2\bigr],
\]
H2 is exactly the condition under which the profit rate per unit of $g$, $e^{-\gamma u}(u-C)$, is strictly concave in the price on the whole band. It is used only in Remark~\ref{rem:H2}; existence, the switching rule and the unimodality result do not need it.
\end{description}

The notation is collected in Table~\ref{tab:notation}.

\begin{table}[t]
\caption{Notation}\label{tab:notation}
\begin{tabular*}{\textwidth}{@{\extracolsep\fill}lp{0.55\textwidth}l}
\toprule
Symbol & Meaning & Unit \\
\midrule
$t\in[0,T]$ & Time; $T$ is the length of the life cycle & quarters \\
$x(t)$ & Cumulative sales & million units \\
$Q(t)=\dot x(t)$ & Sales rate & million units per quarter \\
$u(t)$ & Price (control) & US\$ \\
$N$ & Market potential & million units \\
$\alpha,\beta$ & Coefficients of innovation and imitation & per quarter \\
$\gamma$ & Price sensitivity & per US\$ \\
$C$ & Unit cost & US\$ \\
$\Pmin,\Pmax$ & Price floor and ceiling & US\$ \\
$\eta$ & Required terminal penetration, $x(T)\ge\eta N$ & -- \\
$\xI$ & Bass inflection level, \eqref{eq:xI} & million units \\
$\lambda(t)$ & Costate (shadow value of one more unit of cumulative sales) & US\$ per unit \\
\botrule
\end{tabular*}
\end{table}

\section{The optimal control problem and its basic properties}\label{sec:ocp}

The admissible controls are the measurable functions $u:[0,T]\to U$. The profit rate is $(u-C)Q(x,u)$, and the firm maximizes total profit over the life cycle:
\begin{equation}\label{eq:J}
\max_{u}\ J(u)=\int_0^T\bigl(u(t)-C\bigr)e^{-\gamma u(t)}g\bigl(x(t)\bigr)\,dt
\end{equation}
subject to \eqref{eq:state}, \eqref{eq:band} and \eqref{eq:target}. We call \eqref{eq:J} problem (OCP). Profit is not discounted; Remark~\ref{rem:disc} explains how a discount rate changes the analysis.

\begin{proposition}[Well-posedness]\label{prop:wellposed}
For every admissible control $u$ and every $x_0$ with $0\le x_0<N$, system \eqref{eq:state} has a unique absolutely continuous solution on $[0,T]$. It is strictly increasing and satisfies $x_0\le x(t)<N$ for all $t\in[0,T]$.
\end{proposition}

\begin{proof}
The right-hand side of \eqref{eq:state} is measurable in $t$ and continuously differentiable in $x$, with $|e^{-\gamma u}g'(x)|$ bounded on bounded sets uniformly in $u\in U$. Local existence and uniqueness of a Carath\'eodory solution follow. The constant $x\equiv N$ solves \eqref{eq:state}, so by uniqueness a solution starting at $x_0<N$ can never reach $N$. For $0\le x<N$, $\dot x\ge\alpha e^{-\gamma\Pmax}(N-x)>0$, so $x$ is strictly increasing and satisfies $x_0\le x(t)<N$. Being bounded, the solution extends to the whole interval $[0,T]$.
\end{proof}

\begin{proposition}[Closed form at constant price; inflection point]\label{prop:closed}
Let the price be constant, $u\equiv P$, and set $\rho=e^{-\gamma P}(\alpha+\beta)$ and $K=(N-x_0)/(x_0+\alpha N/\beta)$. Then
\begin{equation}\label{eq:closed}
x(t)=\frac{N-\dfrac{\alpha N}{\beta}Ke^{-\rho t}}{1+Ke^{-\rho t}},\qquad t\ge0.
\end{equation}
Moreover, $x$ has an inflection point at some $t^*>0$ if and only if $\beta>\alpha$ (H0) and $x_0<\xI$, in which case
\begin{equation}\label{eq:tstar}
x(t^*)=\xI=\frac{N(\beta-\alpha)}{2\beta},\qquad t^*=\frac{\ln K}{\rho}.
\end{equation}
The curve is convex before $t^*$ and concave after it, and the inflection is reached within the planning horizon if and only if, in addition, $t^*<T$. Under any admissible price path, $x$ is convex on every interval of constant price on which $x<\xI$ and concave on every such interval on which $x>\xI$.
\end{proposition}

\begin{proof}
Put $y=x+\alpha N/\beta$ and $M=N(\alpha+\beta)/\beta$, so that $N-x=M-y$. By \eqref{eq:g}, $\dot y=e^{-\gamma P}(\beta/N)\,y\,(M-y)$, a logistic equation with rate $e^{-\gamma P}(\beta/N)M=\rho$ and capacity $M$. Its solution is $y(t)=M/(1+Ke^{-\rho t})$ with $K=(M-y_0)/y_0=(N-x_0)/(x_0+\alpha N/\beta)$. Subtracting $\alpha N/\beta$ and using $M-\alpha N/\beta=N$ gives \eqref{eq:closed}. For the inflection point, differentiate \eqref{eq:state} on an interval of constant price: $\ddot x=e^{-\gamma P}g'(x)\dot x$. Since $\dot x>0$, $\ddot x$ has the sign of $g'(x)$, which by \eqref{eq:g} is positive for $x<\xI$ and negative for $x>\xI$. If $\beta\le\alpha$, then $\xI\le0$ and $g'<0$ on $(0,N)$, so $x$ is concave from the start; if $x_0\ge\xI$, $x$ is concave on $[0,\infty)$ for the same reason. Otherwise $x$ increases from $x_0<\xI$ towards $N>\xI$ and crosses $\xI$ exactly once. The logistic $y$ has its inflection point where $Ke^{-\rho t}=1$, which gives $t^*$ in \eqref{eq:tstar}; $t^*>0$ because $x_0<\xI$ is equivalent to $K>1$.
\end{proof}

With the parameters of Table~\ref{tab:params} and $P=\Pmax$, \eqref{eq:closed} gives $x(34)=913.8$ million units, which agrees with a high-accuracy numerical integration of \eqref{eq:state} to within $10^{-9}$.

\begin{proposition}[Feasibility of the penetration target]\label{prop:feas}
For a constant price $P$, let
\begin{equation}\label{eq:Teta}
T_\eta(P)=\frac{1}{e^{-\gamma P}(\alpha+\beta)}\ln\!\left[K\,\frac{\alpha+\eta\beta}{\beta(1-\eta)}\right].
\end{equation}
Then (i) problem (OCP) has an admissible control if and only if $T\ge T_\eta(\Pmin)$; (ii) if $T\ge T_\eta(\Pmax)$, every admissible control satisfies \eqref{eq:target}, and if $T>T_\eta(\Pmax)$ the constraint \eqref{eq:target} is slack at every admissible control. Equivalently, the target is feasible if and only if $\eta\le x(T;\Pmin)/N$.
\end{proposition}

\begin{proof}
Since $e^{-\gamma u}$ decreases in $u$, the comparison principle for \eqref{eq:state} gives $x(t;\Pmax)\le x(t;u)\le x(t;\Pmin)$ for every admissible $u$. By \eqref{eq:closed}, $x(T;P)\ge\eta N$ if and only if $y(T)\ge \eta N+\alpha N/\beta$, that is $1+Ke^{-\rho T}\le(\alpha+\beta)/(\alpha+\eta\beta)$, or $Ke^{-\rho T}\le\beta(1-\eta)/(\alpha+\eta\beta)$, which is $T\ge T_\eta(P)$. Both statements follow, and $T_\eta(P)$ increases with $P$. For $\eta=1/2$, \eqref{eq:Teta} reduces to $T_{1/2}(P)=\rho^{-1}\ln[K(2\alpha+\beta)/\beta]$.
\end{proof}

\begin{proposition}[Existence]\label{prop:exist}
If $T\ge T_\eta(\Pmin)$, problem (OCP) has an optimal control.
\end{proposition}

\begin{proof}
Change the control to $q=e^{-\gamma u}$, which ranges over $[q_1,q_2]$ with $q_1=e^{-\gamma\Pmax}$ and $q_2=e^{-\gamma\Pmin}$, so that $u=-(\ln q)/\gamma$. The dynamics become $\dot x=q\,g(x)$ and the running profit becomes $g(x)\varphi(q)$ with $\varphi(q)=q\bigl(-(\ln q)/\gamma-C\bigr)$. Since $\varphi''(q)=-1/(\gamma q)<0$, $\varphi$ is concave. For each $x\in[0,N]$ the set
\[
\mathcal N(x)=\bigl\{\bigl(g(x)\varphi(q)-s,\ g(x)q\bigr): q_1\le q\le q_2,\ s\ge0\bigr\}
\]
is the image under the linear map $(a,b)\mapsto g(x)(a,b)$, with $g(x)\ge0$, of the hypograph of a concave function over an interval, and is therefore convex. The control set is compact, the states are bounded by Proposition~\ref{prop:wellposed}, the terminal set $[\eta N,N]$ is closed, and the admissible set is nonempty by Proposition~\ref{prop:feas}. The Filippov--Cesari existence theorem \citep{Cesari1983,SeierstadSydsaeter1987} yields an optimal $q^*$, and $u^*=-(\ln q^*)/\gamma$ is an optimal price path.
\end{proof}

\begin{remark}\label{rem:exist}
Existence uses neither H1 nor H2. The condition it needs is the convexity of the augmented velocity set $\mathcal N(x)$, not the concavity of the profit rate in the price.
\end{remark}

\section{Optimal pricing under a price band}\label{sec:opt}

The Hamiltonian of (OCP), with multiplier $\lambda_0\in\{0,1\}$ on the objective, is
\begin{equation}\label{eq:H}
H(x,u,\lambda)=e^{-\gamma u}g(x)\bigl[\lambda_0(u-C)+\lambda\bigr].
\end{equation}

\begin{theorem}[Necessary conditions and switching rule]\label{thm:pmp}
Let $(x^*,u^*)$ be optimal and assume $T>T_\eta(\Pmin)$. Then the problem is normal ($\lambda_0=1$) and there is an absolutely continuous costate $\lambda:[0,T]\to\mathbb R$ such that
\begin{align}
\dot\lambda(t)&=-e^{-\gamma u^*(t)}\bigl(u^*(t)-C+\lambda(t)\bigr)g'\bigl(x^*(t)\bigr),\label{eq:adj}\\
\lambda(T)&\ge0,\qquad \lambda(T)\bigl(x^*(T)-\eta N\bigr)=0,\label{eq:transv}
\end{align}
and, for almost every $t$,
\begin{equation}\label{eq:switch}
u^*(t)=\min\bigl\{\Pmax,\max\{\Pmin,u^\sharp(t)\}\bigr\},\qquad u^\sharp(t)=\frac1\gamma+C-\lambda(t).
\end{equation}
Equivalently,
\begin{itemize}
\item $u^*(t)=\Pmax$ if $\lambda(t)\le 1/\gamma+C-\Pmax$;
\item $u^*(t)=u^\sharp(t)=1/\gamma+C-\lambda(t)$ if $1/\gamma+C-\Pmax<\lambda(t)<1/\gamma+C-\Pmin$;
\item $u^*(t)=\Pmin$ if $\lambda(t)\ge 1/\gamma+C-\Pmin$.
\end{itemize}
In particular $u^*$ is uniquely determined by $\lambda$ and has a continuous representative, which we use throughout.
\end{theorem}

\begin{proof}
The Pontryagin maximum principle with a terminal inequality constraint \citep[][Ch.~2]{Pontryagin2018,SeierstadSydsaeter1987,Clarke2013} gives $\lambda_0\in\{0,1\}$ and an absolutely continuous $\lambda$, not both zero, such that $\dot\lambda=-\partial H/\partial x$, which is \eqref{eq:adj} when $\lambda_0=1$; the transversality condition for the terminal set $\{x(T)\ge\eta N\}$ in a maximization problem, $\lambda(T)\ge0$ with $\lambda(T)=0$ if $x^*(T)>\eta N$, which is \eqref{eq:transv}; and $H(x^*,u^*,\lambda)=\max_{u\in U}H(x^*,u,\lambda)$ for almost every $t$.

\emph{Normality.} Suppose $\lambda_0=0$. Then \eqref{eq:adj} becomes the linear equation $\dot\lambda=-\lambda e^{-\gamma u^*}g'(x^*)$, so $\lambda$ never changes sign and $\lambda(T)\neq0$. By \eqref{eq:transv}, $\lambda(T)>0$, hence $\lambda>0$ on $[0,T]$. The Hamiltonian $\lambda e^{-\gamma u}g(x^*)$ is then maximized by $u^*\equiv\Pmin$, because $g(x^*)>0$ by Proposition~\ref{prop:wellposed}. Condition \eqref{eq:transv} then requires $x^*(T)=\eta N$, but Proposition~\ref{prop:feas} gives $x(T;\Pmin)>\eta N$ when $T>T_\eta(\Pmin)$. This contradiction shows $\lambda_0=1$.

\emph{Switching rule.} With $\lambda_0=1$, maximizing $H$ over $u\in U$ amounts to maximizing $\psi(u)=e^{-\gamma u}(u-C+\lambda)$, because $g(x^*)>0$. Now $\psi'(u)=e^{-\gamma u}\bigl[1-\gamma(u-C+\lambda)\bigr]$, which is positive for $u<u^\sharp$ and negative for $u>u^\sharp$. So $\psi$ is strictly increasing up to $u^\sharp$ and strictly decreasing after it, and its unique maximizer on $U$ is the projection of $u^\sharp$ onto $U$, which is \eqref{eq:switch}. The three cases follow by comparing $u^\sharp=1/\gamma+C-\lambda$ with $\Pmin$ and $\Pmax$. Continuity follows from the continuity of $\lambda$ and of the projection.
\end{proof}

The interior price $u^\sharp$ can be interpreted as follows. Without diffusion effects, the firm would maximize $e^{-\gamma u}(u-C)$ and charge the static monopoly price $1/\gamma+C$. The costate $\lambda(t)$ is the value of one more unit of cumulative sales at time $t$: through word of mouth it raises future demand when $g'(x)>0$, and through saturation it lowers future demand when $g'(x)<0$; a binding target adds the terminal value $\lambda(T)>0$. The optimal price is the static price minus this dynamic value, clipped to the band.

\begin{remark}\label{rem:H2}
Because $\psi$ is strictly unimodal for every value of $\lambda$, the maximizer in \eqref{eq:switch} is unique without H2. Assumption H2 adds that the profit rate $e^{-\gamma u}(u-C)$ is strictly concave in the price on the whole band, so that a marginal change of the price within the band has a diminishing effect on profit. It is not needed for Propositions~\ref{prop:wellposed} to~\ref{prop:exist} or Theorem~\ref{thm:pmp}.
\end{remark}

\begin{theorem}[Sufficiency]\label{thm:suff}
Let $(x^*,u^*,\lambda)$ satisfy \eqref{eq:state}, \eqref{eq:band}, \eqref{eq:target} and \eqref{eq:adj} to \eqref{eq:switch}. If
\begin{equation}\label{eq:suff}
\lambda(t)>C-\Pmax\qquad\text{for all }t\in[0,T],
\end{equation}
then $u^*$ is optimal for (OCP).
\end{theorem}

\begin{proof}
The maximized Hamiltonian is $H^0(x,\lambda)=\Psi(\lambda)g(x)$ with $\Psi(\lambda)=\max_{u\in U}e^{-\gamma u}(u-C+\lambda)$. Under \eqref{eq:suff}, $\Psi(\lambda(t))\ge e^{-\gamma\Pmax}(\Pmax-C+\lambda(t))>0$, and $g$ is concave by \eqref{eq:g}. Hence $H^0(\cdot,\lambda(t))$ is concave in $x$ for every $t$. The terminal set $\{x\ge\eta N\}$ is convex and \eqref{eq:transv} holds, so the Arrow sufficiency theorem \citep[][Thm.~3.4]{SeierstadSydsaeter1987,KamienSchwartz2012} applies and $u^*$ is optimal.
\end{proof}

Condition \eqref{eq:suff} does not have to be checked separately: it holds along every normal extremal. The reason is that (OCP) is autonomous, so the Hamiltonian is constant along an extremal.

\begin{proposition}[Constant Hamiltonian]\label{prop:H}
Let $(x^*,u^*,\lambda)$ satisfy the conditions of Theorem~\ref{thm:pmp} with $\lambda_0=1$. Then there is a constant $h>0$ such that
\begin{equation}\label{eq:Hconst}
e^{-\gamma u^*(t)}g\bigl(x^*(t)\bigr)\bigl(u^*(t)-C+\lambda(t)\bigr)=h\qquad\text{for all }t\in[0,T].
\end{equation}
In particular $u^*(t)-C+\lambda(t)>0$ and $\lambda(t)>C-\Pmax$ for all $t$.
\end{proposition}

\begin{proof}
The dynamics and the running profit do not depend explicitly on $t$, so the maximized Hamiltonian $H^0(x^*(t),\lambda(t))=H(x^*(t),u^*(t),\lambda(t))$ is constant on $[0,T]$ \citep[][Ch.~2]{SeierstadSydsaeter1987,Clarke2013}; call this constant $h$. At $t=T$, $u^*(T)\ge\Pmin>C$ by H1, $\lambda(T)\ge0$ by \eqref{eq:transv} and $g(x^*(T))>0$ by Proposition~\ref{prop:wellposed}, so $h\ge e^{-\gamma u^*(T)}g(x^*(T))(\Pmin-C)>0$. Since $e^{-\gamma u^*}g(x^*)>0$ on $[0,T]$, \eqref{eq:Hconst} gives $u^*-C+\lambda>0$, hence $\lambda>C-u^*\ge C-\Pmax$.
\end{proof}

\begin{corollary}[The necessary conditions are sufficient]\label{cor:nec-suff}
Under H1 and $T>T_\eta(\Pmin)$, every $(x^*,u^*,\lambda)$ that satisfies the conditions of Theorem~\ref{thm:pmp} is a global optimum of (OCP).
\end{corollary}

\begin{proof}
By Proposition~\ref{prop:H}, condition \eqref{eq:suff} holds, and Theorem~\ref{thm:suff} applies.
\end{proof}

The constant $h$ also gives the optimal price in feedback form, as a function of cumulative sales alone. Write $\Pi(v)=\min\{\Pmax,\max\{\Pmin,v\}\}$ for the projection onto the band.

\begin{proposition}[Feedback form of the optimal price]\label{prop:feedback}
Let $(x^*,u^*,\lambda)$ and $h$ be as in Proposition~\ref{prop:H}. Then, for all $t\in[0,T]$,
\begin{equation}\label{eq:feedback}
u^*(t)=\mathcal U\bigl(x^*(t)\bigr),\qquad \mathcal U(x)=\Pi\!\left(\frac1\gamma\ln\frac{g(x)}{\gamma h}\right).
\end{equation}
Consequently the price leaves the floor where $g(x)=\gamma h\,e^{\gamma\Pmin}$ and is at the ceiling where $g(x)\ge\gamma h\,e^{\gamma\Pmax}$, each level being a root of a quadratic equation in $x$; the time at which cumulative sales reach $x$ is $t(x)=\int_{x_0}^{x}e^{\gamma\,\mathcal U(s)}/g(s)\,ds$, and the optimal profit is $J^*=\int_{x_0}^{x^*(T)}\bigl(\mathcal U(s)-C\bigr)\,ds$. The constant $h$ is determined by one scalar equation:
\begin{enumerate}
\item[(a)] if the target binds, $\displaystyle T=\int_{x_0}^{\eta N}\frac{e^{\gamma\,\mathcal U(s)}}{g(s)}\,ds$;
\item[(b)] if the target is slack, $h=e^{-\gamma\bar u}g\bigl(x^*(T)\bigr)(\bar u-C)$ with $\bar u=\Pi(1/\gamma+C)$, where $x^*(T)$ solves $T=\int_{x_0}^{x^*(T)}e^{\gamma\,\mathcal U(s)}/g(s)\,ds$.
\end{enumerate}
In case (a), the right-hand side of the equation is nonincreasing in $h$, and strictly decreasing at every $h$ for which $\mathcal U$ takes interior values on a set of positive measure. Under this condition the equation has at most one solution; it holds in every binding case of Section~\ref{sec:num}.
\end{proposition}

\begin{proof}
Fix $t$ and write $u^\sharp=1/\gamma+C-\lambda(t)$, so that $u^*-C+\lambda=1/\gamma-(u^\sharp-u^*)$. If $\Pmin<u^\sharp<\Pmax$, then $u^*=u^\sharp$ and \eqref{eq:Hconst} reads $h=\gamma^{-1}e^{-\gamma u^*}g(x^*)$, which is \eqref{eq:feedback} without projection. If $u^\sharp\le\Pmin$, then $u^*=\Pmin$ and $\Pmin-C+\lambda\ge1/\gamma$, so $h\ge\gamma^{-1}e^{-\gamma\Pmin}g(x^*)$, that is $\gamma^{-1}\ln(g(x^*)/(\gamma h))\le\Pmin$, and the projection returns $\Pmin$. If $u^\sharp\ge\Pmax$, then $u^*=\Pmax$ and $0<\Pmax-C+\lambda\le1/\gamma$ by Proposition~\ref{prop:H}, so $h\le\gamma^{-1}e^{-\gamma\Pmax}g(x^*)$ and the projection returns $\Pmax$. This proves \eqref{eq:feedback}. Since $x^*$ is strictly increasing, $dt=dx/\dot x=e^{\gamma\,\mathcal U(x)}dx/g(x)$, which gives $t(x)$ and, with $(u-C)\dot x\,dt=(u-C)\,dx$, the expression for $J^*$. In case (a), $x^*(T)=\eta N$. In case (b), $\lambda(T)=0$ and \eqref{eq:Hconst} at $t=T$ gives $h=e^{-\gamma u^*(T)}g(x^*(T))(u^*(T)-C)$ with $u^*(T)=\bar u$ by \eqref{eq:switch}. Finally, $\mathcal U$ is nonincreasing in $h$ and strictly decreasing where it is interior, so the integral in (a) is strictly decreasing in $h$ whenever the price is interior on a set of positive length.
\end{proof}

Proposition~\ref{prop:feedback} reduces (OCP) to a scalar equation for $h$ and gives a third, independent numerical method (Section~\ref{sec:num-methods}). It also gives the switching quantities in closed form once $h$ is known.

\subsection{Structure of the optimal price path}\label{sec:unimodal}

The next result is the main structural property of the optimal policy. It holds for every band and every feasible target.

\begin{theorem}[Unimodality of the optimal price]\label{thm:unimodal}
Let $(x^*,u^*,\lambda)$ satisfy the conditions of Theorem~\ref{thm:pmp} with $\lambda_0=1$, let $\xI$ be the inflection level \eqref{eq:xI}, and let
\[
\hat t=\inf\{t\in[0,T]: x^*(t)\ge\xI\},
\]
with $\hat t=T$ if the set is empty. Then:
\begin{enumerate}
\item[(i)] $u^*$ is nondecreasing on $[0,\hat t]$ and nonincreasing on $[\hat t,T]$;
\item[(ii)] on every open interval on which $\Pmin<u^*(t)<\Pmax$, $u^*$ is continuously differentiable and
\begin{equation}\label{eq:udot}
\dot u^*(t)=\frac{1}{\gamma}\,e^{-\gamma u^*(t)}\,g'\bigl(x^*(t)\bigr),
\end{equation}
so that $u^*$ is strictly increasing on such an interval before $\hat t$ and strictly decreasing after $\hat t$;
\item[(iii)] $u^*$ attains its maximum over $[0,T]$ at $\hat t$; if $\Pmin<u^*(\hat t)<\Pmax$, this maximum is strict, and if $u^*(\hat t)=\Pmax$ the set of maximizing times may be an interval.
\end{enumerate}
In particular, if $\beta\le\alpha$ or $x_0\ge\xI$ then $\hat t=0$ and the optimal price is nonincreasing, and if $x^*(T)\le\xI$ the optimal price is nondecreasing on the whole horizon.
\end{theorem}

\begin{proof}
By Proposition~\ref{prop:wellposed}, $x^*$ is continuous and strictly increasing, and by \eqref{eq:g} $g$ is strictly increasing on $[0,\xI]$ and strictly decreasing on $[\xI,N]$. Hence $t\mapsto g(x^*(t))$ is strictly increasing on $[0,\hat t]$ and strictly decreasing on $[\hat t,T]$. By Proposition~\ref{prop:feedback}, $u^*(t)=\Phi\bigl(g(x^*(t))\bigr)$ with $\Phi(v)=\Pi\bigl(\gamma^{-1}\ln(v/(\gamma h))\bigr)$, which is nondecreasing in $v$ and strictly increasing where it is interior. This gives (i). On an open interval where $\Pmin<u^*<\Pmax$, $u^*(t)=\gamma^{-1}\ln\bigl(g(x^*(t))/(\gamma h)\bigr)$ is continuously differentiable and
\[
\dot u^*=\frac{1}{\gamma}\,\frac{g'(x^*)\,\dot x^*}{g(x^*)}=\frac1\gamma\,e^{-\gamma u^*}g'(x^*),
\]
which is \eqref{eq:udot}; its sign is that of $g'(x^*(t))$, positive before $\hat t$ and negative after. Statement (iii) follows from (i) and (ii), because $g(x^*(t))$ is largest at $t=\hat t$. If $\beta\le\alpha$ or $x_0\ge\xI$, then $\hat t=0$; if $x^*(T)\le\xI$, then $\hat t=T$.
\end{proof}

Theorem~\ref{thm:unimodal} explains the shape of the optimal policy without solving the problem. While the market is below its inflection level, an extra sale raises future demand through word of mouth and the costate falls over time, so the firm moves its price up; once the market is past the inflection level, saturation dominates, the costate rises again and the price can only move down. In the unconstrained and undiscounted case this agrees with the classical observation that the price rises while the diffusion effect dominates and falls afterwards \citep{RobinsonLakhani1975,Kalish1983}. Theorem~\ref{thm:unimodal} shows that the property survives both the price band and the terminal penetration constraint, which enters only through the constant $h$. The highest price is charged when cumulative sales reach the Bass inflection level: the maximum is strict when the price is interior at that time, and it is a plateau when the ceiling is active around it. The rate \eqref{eq:udot} does not depend on $\lambda$, on $C$ or on the band, so the slope of an interior arc is determined by the diffusion alone.

\begin{remark}[The feasibility boundary]\label{rem:boundary}
Theorem~\ref{thm:pmp} assumes $T>T_\eta(\Pmin)$. If $T=T_\eta(\Pmin)$, the only admissible price path, up to equality almost everywhere, is $u\equiv\Pmin$: any price above $\Pmin$ on a set of positive measure strictly lowers $e^{-\gamma u}$ there and, by the strict comparison principle for \eqref{eq:state}, gives $x(T)<x(T;\Pmin)=\eta N$. The optimal price is then constant, and the conclusions of Theorem~\ref{thm:unimodal} hold trivially. If $T<T_\eta(\Pmin)$, no admissible price path exists (Proposition~\ref{prop:feas}).
\end{remark}

\begin{corollary}[Admissible regime sequences]\label{cor:regimes}
Under the conditions of Theorem~\ref{thm:unimodal}, there are times $0\le\tau_1\le\tau_2\le\hat t\le\tau_3\le\tau_4\le T$ such that
\[
\begin{aligned}
&u^*=\Pmin\ \text{on }[0,\tau_1],\qquad u^*\nearrow\ \text{on }(\tau_1,\tau_2),\qquad u^*=\Pmax\ \text{on }[\tau_2,\tau_3],\\
&u^*\searrow\ \text{on }(\tau_3,\tau_4),\qquad u^*=\Pmin\ \text{on }[\tau_4,T],
\end{aligned}
\]
where $\nearrow$ and $\searrow$ denote interior arcs that are strictly increasing and strictly decreasing, and any of the five phases may be empty (if $u^*$ does not reach $\Pmax$, the ceiling phase is replaced by a single interior peak at $\hat t$). In particular:
\begin{enumerate}
\item[(a)] a policy that charges the ceiling and later moves to a lower price, such as a mid-life price cut, can be optimal only if the price decrease takes place after $\hat t$;
\item[(b)] a policy that returns to the floor after leaving it can be optimal only if the return takes place after $\hat t$;
\item[(c)] if the price is interior at $\hat t$, the optimal price attains its maximum exactly when cumulative sales reach the inflection level $\xI$.
\end{enumerate}
\end{corollary}

\begin{proof}
On $[0,\hat t]$, $u^*$ is continuous and nondecreasing with values in $[\Pmin,\Pmax]$, so $\{t\le\hat t:u^*(t)=\Pmin\}$ is an initial interval $[0,\tau_1]$ (possibly empty) and $\{t\le\hat t:u^*(t)=\Pmax\}$ is a final interval $[\tau_2,\hat t]$ (possibly empty). In between, $u^*$ is interior and, by Theorem~\ref{thm:unimodal}(ii), strictly increasing. The same argument on $[\hat t,T]$ with a nonincreasing function gives $\tau_3$ and $\tau_4$. Statements (a) to (c) are immediate.
\end{proof}

For marketing practice, Corollary~\ref{cor:regimes} implies that penetration pricing (low first, then higher) and late-life price reductions are the only directions of price movement that can be optimal, and that they are separated by the inflection point of the diffusion. A skimming strategy that starts at the ceiling and cuts the price is optimal only if the market is already past its inflection level when the cut occurs. Section~\ref{sec:num} shows instances of the patterns floor--rising--ceiling and floor--rising--falling, and the case of a constant ceiling price.

\begin{proposition}[End-of-life pricing]\label{prop:end}
Let $(x^*,u^*,\lambda)$ be as in Theorem~\ref{thm:pmp}.
\begin{enumerate}
\item[(i)] If the target is slack, $x^*(T)>\eta N$, then $\lambda(T)=0$ and the final price is the static monopoly price clipped to the band: $u^*(T)=\min\{\Pmax,\max\{\Pmin,1/\gamma+C\}\}$.
\item[(ii)] If, in addition, $x^*(T)>\xI$ (the market is past its inflection point at the end of the life cycle), then $\lambda(t)<0$ on an interval $(T-\varepsilon,T)$, so the price just before $T$ is at least the clipped static price. If $1/\gamma+C\ge\Pmax$, the price ends at the ceiling.
\item[(iii)] If the target binds, $x^*(T)=\eta N$, then $\lambda(T)\ge0$ and the final price is $u^*(T)=\min\{\Pmax,\max\{\Pmin,1/\gamma+C-\lambda(T)\}\}$, which equals $\Pmin$ (an end-of-life clearance at the floor) whenever $\lambda(T)\ge1/\gamma+C-\Pmin$.
\end{enumerate}
\end{proposition}

\begin{proof}
(i) and (iii) follow from \eqref{eq:transv} and \eqref{eq:switch}. For (ii), \eqref{eq:adj} at $t=T$ with $\lambda(T)=0$ gives $\dot\lambda(T)=-e^{-\gamma u^*(T)}\bigl(u^*(T)-C\bigr)g'(x^*(T))$. Here $u^*(T)-C>0$ by H1 and $g'(x^*(T))<0$ because $x^*(T)>\xI$, so $\dot\lambda(T)>0$ and $\lambda<0$ just before $T$. Then $u^\sharp>1/\gamma+C$ there, and \eqref{eq:switch} gives the claim.
\end{proof}

\begin{corollary}[The ceiling binds throughout]\label{cor:ceiling}
If $\lambda(t)\le1/\gamma+C-\Pmax$ for all $t$, then $u^*\equiv\Pmax$. This holds in particular when $T>T_\eta(\Pmax)$ and the costate $\bar\lambda$ obtained by integrating \eqref{eq:adj} backward from $\bar\lambda(T)=0$ along $u\equiv\Pmax$ satisfies $C-\Pmax<\bar\lambda(t)\le1/\gamma+C-\Pmax$ on $[0,T]$; then $u\equiv\Pmax$ satisfies all the conditions of Theorems~\ref{thm:pmp} and~\ref{thm:suff} and is optimal.
\end{corollary}

\begin{proof}
The first statement is the first case of \eqref{eq:switch}. For the second, $T>T_\eta(\Pmax)$ makes \eqref{eq:target} slack at $u\equiv\Pmax$ (Proposition~\ref{prop:feas}), so $\bar\lambda(T)=0$ satisfies \eqref{eq:transv}; the upper bound on $\bar\lambda$ makes \eqref{eq:switch} return $\Pmax$, and the lower bound is \eqref{eq:suff}.
\end{proof}

Corollary~\ref{cor:ceiling} requires $T>T_\eta(\Pmax)$. When $T<T_\eta(\Pmax)$, as in the calibrated case of Section~\ref{sec:num-base}, charging the ceiling throughout violates the target, and the optimal price must leave the ceiling at some point.

\begin{remark}[Discounting]\label{rem:disc}
With a discount rate $\delta>0$ the objective becomes $\int_0^Te^{-\delta t}(u-C)e^{-\gamma u}g(x)\,dt$. In current-value form the switching rule \eqref{eq:switch} is unchanged, and the adjoint equation \eqref{eq:adj} acquires the term $\delta\lambda$ on the right-hand side. On an interior arc \eqref{eq:udot} then becomes $\dot u^*=\gamma^{-1}e^{-\gamma u^*}g'(x^*)-\delta\lambda$, where $\lambda$ is the current-value costate. With a positive current-value costate, discounting lowers the growth rate of an interior optimal price and may lead to an earlier price peak. The problem is no longer autonomous in present-value form, so Proposition~\ref{prop:H} and the feedback form \eqref{eq:feedback} do not carry over directly. The price sensitivity $\gamma$ is not a discount rate; it measures how the adoption rate responds to price.
\end{remark}

\section{Comparative statics of the diffusion}\label{sec:cs}

\begin{proposition}\label{prop:cs}
Fix any admissible price path $u(\cdot)$ and let $x(t;\alpha,\beta)$ solve \eqref{eq:state}. Then for every $t$ with $0<t\le T$,
\begin{equation}\label{eq:cs}
\frac{\partial x}{\partial\alpha}(t)>0\qquad\text{and}\qquad\frac{\partial x}{\partial\beta}(t)>0 .
\end{equation}
\end{proposition}

\begin{proof}
Write $f(x,\alpha,\beta,t)=e^{-\gamma u(t)}(\alpha+\beta x/N)(N-x)$. On $0\le x<N$, $\partial f/\partial\alpha=e^{-\gamma u}(N-x)>0$ and $\partial f/\partial\beta=e^{-\gamma u}x(N-x)/N\ge0$, with strict inequality for $x>0$. The sensitivity $s=\partial x/\partial\alpha$ solves the linear equation $\dot s=f_x s+f_\alpha$ with $s(0)=0$, whose solution is
\[
s(t)=\int_0^t\exp\Bigl(\int_\tau^t f_x\bigl(x(r),r\bigr)\,dr\Bigr)f_\alpha\bigl(x(\tau),\tau\bigr)\,d\tau>0 .
\]
The same argument applies to $\beta$, using $x(t)>0$ for $t>0$.
\end{proof}

Proposition~\ref{prop:cs} holds for a \emph{fixed} price path: a market with stronger innovation or stronger word of mouth sells more at every date when the price path is held fixed. It does not by itself give the comparative statics of the \emph{optimal} policy, because the optimal price path changes with $\alpha$ and $\beta$, and a change in the parameters can lead the firm to price higher and sell less. How the switching times and the quantities sold before each switch respond to $\alpha$ and $\beta$ depends on the costate; we study it numerically in Section~\ref{sec:num-diff} and report the results as numerical observations for the tested values.

\section{Numerical illustration}\label{sec:num}

We illustrate the results of Sections~\ref{sec:ocp} to~\ref{sec:cs} with quarterly iPhone sales. The diffusion parameters are estimated from observed sales, the price coefficient $\gamma$ is calibrated because the data do not identify it, and the price band is a counterfactual. All results use the single parameter set of Table~\ref{tab:params}, and Sections~\ref{sec:num-eta} to~\ref{sec:num-cap} vary one parameter at a time around it.

\subsection{Calibration}\label{sec:num-cal}

We use Apple's quarterly iPhone unit sales and iPhone net sales, as reported in its Forms 10-Q and 10-K, from Q2 2010 to Q3 2018 (34 quarters). Apple's fiscal year ends in late September, so its fiscal first quarter is the October--December quarter of the previous calendar year. We label quarters by calendar quarter throughout: the sample runs from fiscal Q3 2010 to fiscal Q4 2018, and the holiday quarter of the seasonal factors below is fiscal Q1. Apple files no Form 10-Q for its fourth fiscal quarter, so fourth-quarter figures are obtained as the fiscal-year totals in Form 10-K minus the first three quarters. The average selling price of quarter $k$, $u_k$, is iPhone net sales divided by units; it ranges from 561 to 796 US\$. The initial condition $x_0=51.24$ million units is the cumulative number of iPhones sold before the start of the sample.

Within each quarter the price is held at $u_k$, and \eqref{eq:state} is integrated with a fourth-order Runge--Kutta scheme to give the model's sales in that quarter, $\Delta x_k(\theta)$. iPhone sales are strongly seasonal, with a peak in every holiday quarter (product launches fall in September). We therefore fit
\[
S_k=s_{q(k)}\,\Delta x_k(\theta)+\varepsilon_k,
\]
where $S_k$ is observed sales and $s_1,\dots,s_4$ are multiplicative seasonal factors normalized to mean one. The seasonal factors are used only in the estimation; the control problem uses the deseasonalized dynamics \eqref{eq:state}. The parameters $\alpha$, $\beta$, $N$ and $s_q$ are estimated by nonlinear least squares (minimizing $\sum_k\varepsilon_k^2$) with a trust-region reflective algorithm \citep[SciPy;][]{Virtanen2020}, from 27 starting points $\alpha\in\{0.003,0.01,0.03\}$, $\beta\in\{0.08,0.15,0.3\}$, $N\in\{1600,2200,3500\}$, under the bound that $N$ is at least the cumulative sales in Q3 2018 (1468 million). Standard errors come from the Jacobian at the optimum.

\begin{figure}[t]
\centering
\includegraphics[width=0.72\textwidth]{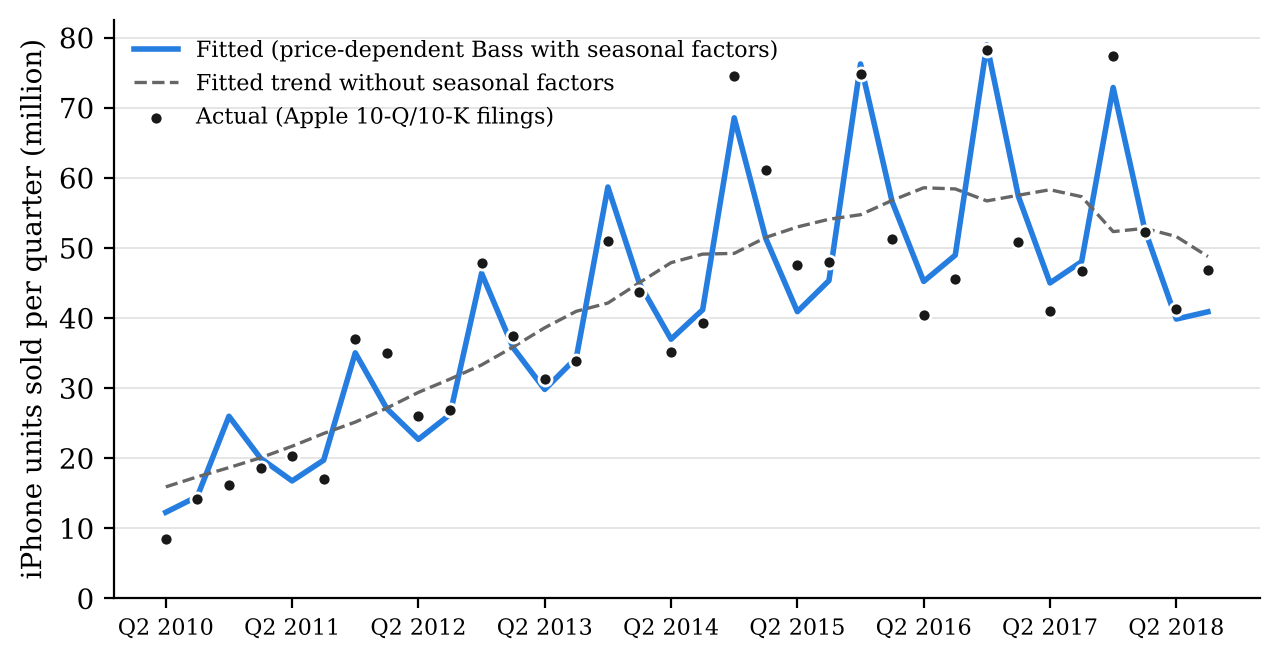}
\caption{Quarterly iPhone unit sales, Q2 2010 to Q3 2018, and the fitted model with seasonal factors (Section~\ref{sec:num-cal})}\label{fig:fit}
\end{figure}

The estimates, per quarter, are $\hat\alpha=0.00624$ (s.e.\ 0.00074), $\hat\beta=0.1209$ (0.0096) and $\hat N=2271$ (138) million units. The seasonal factors are 1.39 for the holiday quarter (October--December), and 1.00, 0.77 and 0.84 for the following three quarters. The fit gives $R^2=0.938$, a root mean squared error of 4.4 million units per quarter and a mean absolute percentage error of 10.6\% (Fig.~\ref{fig:fit}).

The price coefficient is not identified from these data. When it is estimated jointly, it takes the wrong sign ($\hat\gamma=-0.0019$, s.e.\ 0.00045), because Apple's average selling price rises in the quarters in which new flagship models are launched and demand is highest, so the quarterly price series is endogenous. The plain Bass model ($\gamma=0$) fits about as well as the model with $\gamma$ fixed ($R^2=0.948$ against $0.938$). Together with the wrong-signed free estimate, this suggests that aggregate quarterly data do not reliably identify the price response. We therefore calibrate $\gamma$ rather than estimate it. The value $\gamma=0.00042$ per US\$ implies a price elasticity of the sales rate, $\zeta=-\gamma u$, between $-0.24$ and $-0.33$ at the observed average selling prices and between $-0.38$ and $-0.63$ on the band. These are inelastic values, as expected for the demand of a whole product line, in which a price change mainly shifts the timing of adoption; they lie well below in absolute value the brand-level elasticities reported in meta-analyses of econometric sales models, which average about $-1.8$ \citep{Tellis1988} and $-2.6$ \citep{Bijmolt2005}, because brand-level elasticities include switching between competing brands. Since this choice drives the pricing results, Section~\ref{sec:num-gamma} reports them for $\gamma$ between 0.0002 and 0.00053 and gives the value above which the penetration target cannot be met.

Time is measured in quarters, and $N$ is the market potential of the iPhone line as a whole, across model generations. The control problem is therefore solved at the level of the product line over the observed horizon, $T=34$ quarters, with $x_0=51.24$ and the target $x(T)\ge\eta N$ with $\eta=0.5$, that is 1135.5 million units. The value $\eta=0.5$ is a reference choice (half of the market potential by the end of the horizon); Section~\ref{sec:num-eta} treats $\eta$ as a parameter. The unit cost $C$ is set from the teardown estimate of the bill of materials of the iPhone X, about 370 US\$ \citep{Gurman2017}, rounded up to $C=400$ US\$ to cover assembly and logistics.

The price band $[\Pmin,\Pmax]=[900,1500]$ is a counterfactual. The smartphone market is not price-regulated, and the band lies above the observed average selling prices, which mix new flagship models with older and cheaper ones; it should therefore be read as an experiment on a premium product line rather than as a description of Apple's pricing. The band can be interpreted in three ways: as a regulatory band that a regulator could impose on a product of this kind, as a commercial restriction (a floor that protects the premium positioning of the line and a ceiling above which buyers switch to competing flagship devices), or as the range within which management is willing to price. We place it around the iPhone X launch prices (999 to 1149 US\$). The same framework applies directly to products under explicit price regulation, such as fuel \citep{BerezvaiHelfrich2024} or medicines \citep{Bardey2021}.

The parameters are collected in Table~\ref{tab:params}. All three assumptions hold: $\beta>\alpha$ (H0), $\Pmin=900>400=C$ (H1) and $\Pmax=1500<2/\gamma+C\approx5162$ (H2). Since $N$ is measured in million units and prices in US\$, profits are in US\$ million; we report them in US\$ billion. Because $N$ covers several product generations, profit levels are best read in relative terms.

\begin{table}[t]
\caption{Parameters of the calibrated illustration}\label{tab:params}
\begin{tabular*}{\textwidth}{@{\extracolsep\fill}lll}
\toprule
Parameter & Value & Unit \\
\midrule
$\alpha$ (innovation) & 0.00624 & per quarter (estimated) \\
$\beta$ (imitation) & 0.121 & per quarter (estimated) \\
$N$ (market potential) & 2271 & million units (estimated) \\
$\gamma$ (price sensitivity) & 0.00042 & per US\$ (calibrated) \\
$C$ (unit cost) & 400 & US\$ \\
$\Pmin$ (price floor) & 900 & US\$ \\
$\Pmax$ (price ceiling) & 1500 & US\$ \\
$T$ (horizon) & 34 & quarters \\
$x_0$ (initial cumulative sales) & 51.24 & million units \\
$\eta$ (required penetration) & 0.5 & target $\eta N=1135.5$ million units \\
\botrule
\end{tabular*}
\end{table}

By Proposition~\ref{prop:feas}, $T_\eta(\Pmin)=30.71$ and $T_\eta(\Pmax)=39.51$ quarters. Since
\[
T_\eta(\Pmin)=30.71<T=34<39.51=T_\eta(\Pmax),
\]
the target is feasible, but it is not automatically satisfied. At the ceiling throughout, cumulative sales reach only $x(34;\Pmax)=913.8<1135.5$ million units, so charging $\Pmax$ for the whole horizon is infeasible; at the floor throughout they reach $x(34;\Pmin)=1304.2$. Because $x(T;P)$ decreases in $P$, the highest constant price that meets the target is the root of $x(T;P)=\eta N$, namely $\bar P=1142.61$ US\$. We use $\bar P$ as the static benchmark for the dynamic policy.

\subsection{Numerical methods}\label{sec:num-methods}

We solve (OCP) with three independent methods.

The indirect method is the forward--backward sweep \citep{LenhartWorkman2007}, which iterates on the conditions of Theorem~\ref{thm:pmp}: given a price path, \eqref{eq:state} is integrated forward with a fourth-order Runge--Kutta scheme and \eqref{eq:adj} backward with a second-order scheme on a uniform grid of 1200 steps ($\Delta t=0.028$ quarter); the price is updated by \eqref{eq:switch} with a relaxation factor of 0.5, and the iteration stops when the maximum change of the price is below $10^{-7}$ US\$. When the resulting $x(T)$ falls short of $\eta N$, the terminal value $\lambda(T)>0$ is found by bisection (60 steps) so that $x(T)=\eta N$, as \eqref{eq:transv} requires.

In the direct method, the price is discretized as a piecewise-constant function on 120 intervals, the state is integrated with a fourth-order Runge--Kutta scheme, and the resulting nonlinear program, with \eqref{eq:target} as an inequality constraint, is solved by sequential quadratic programming \citep[SLSQP;][]{Kraft1988,Virtanen2020} from three starting points ($u\equiv\Pmin$, $u\equiv\Pmax$ and the midpoint).

The feedback method rests on Proposition~\ref{prop:feedback}, by which the optimal policy is determined by the scalar $h$. We solve the scalar equation (a) or (b) of Proposition~\ref{prop:feedback} by Brent's method, with the integrals computed by the trapezoidal rule on 20{,}001 points, and we obtain the regime boundaries from the roots of $g(x)=\gamma h\,e^{\gamma P}$ for $P\in\{\Pmin,\Pmax\}$.

The direct and indirect methods agree on five cases that cover every regime pattern reported below (ceiling throughout; floor, rising price and ceiling, with a slack or a binding target; floor, rising price and falling price), with a largest relative difference in optimal profit of 0.0003\%. The feedback and indirect methods agree on all 30 cases of Sections~\ref{sec:num-base} to~\ref{sec:num-cap}, with a largest relative difference of $3\times10^{-8}$. Along every indirect solution the Hamiltonian is constant to within a relative variation of $2\times10^{-6}$, as Proposition~\ref{prop:H} predicts, and the computed price path satisfies the monotonicity property of Theorem~\ref{thm:unimodal}. Regime boundaries are computed with the feedback method and reported to one decimal.

\subsection{Calibrated case: floor, rising price, ceiling}\label{sec:num-base}

\begin{figure}[t]
\centering
\includegraphics[width=\textwidth]{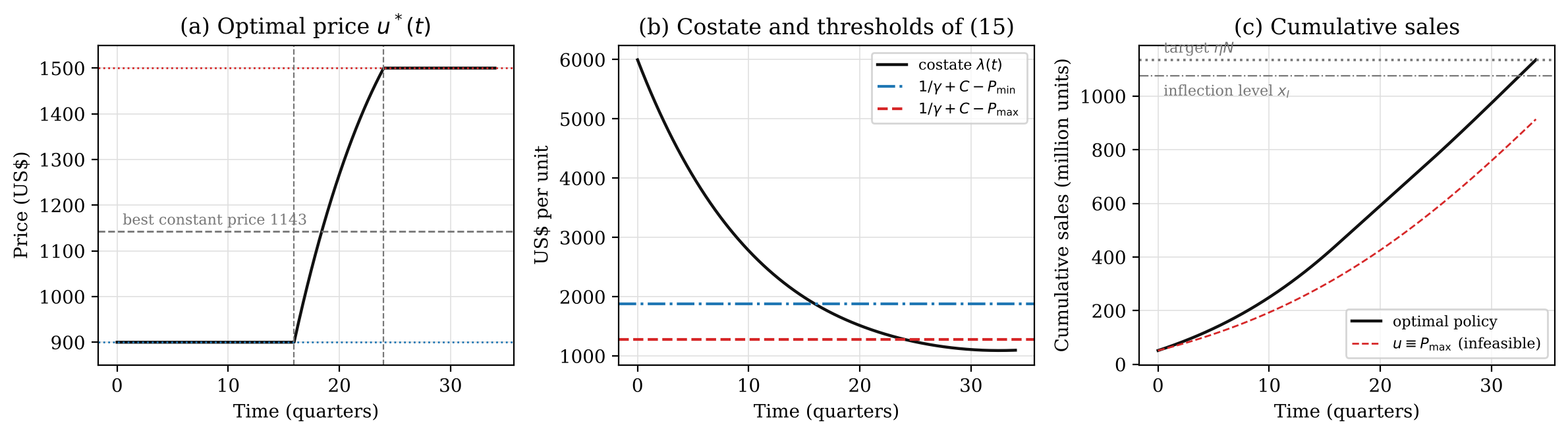}
\caption{Calibrated case (Table~\ref{tab:params}). (a) Optimal price: the floor until quarter 15.9, a rising interior price until quarter 24.0, then the ceiling; the dashed line is the best feasible constant price $\bar P=1143$ US\$. (b) Costate $\lambda(t)$ and the thresholds of \eqref{eq:switch}: the price is at the floor above the dash-dotted line and at the ceiling below the dashed line. (c) Cumulative sales under the optimal policy and under $u\equiv\Pmax$, which misses the target $\eta N$ (dotted)}\label{fig:base}
\end{figure}

The static monopoly price is $1/\gamma+C=2381+400=2781$ US\$, far above the ceiling, so without the target and without diffusion effects the firm would charge $\Pmax$. The target changes this. The optimal policy (Fig.~\ref{fig:base}) has three phases. From quarter 0 to 15.9 the price is at the floor. The costate is large ($\lambda(0)=5997$ US\$ per unit), because early sales generate word of mouth and help meet the target, and it lies above the threshold $1/\gamma+C-\Pmin=1881$; cumulative sales reach 439.8 million units. From quarter 15.9 to 24.0 the costate falls through 1881, and the price leaves the floor and rises continuously along $u^\sharp=1/\gamma+C-\lambda$, at the rate \eqref{eq:udot}, from 900 to 1500 US\$; cumulative sales reach 739.7 million units. From quarter 24.0 to 34 the costate is below $1/\gamma+C-\Pmax=1281$ and the ceiling binds.
The target binds, $x(T)=1135.5$, with $\lambda(T)=1096$, and the optimal profit is 882.5 US\$ billion. The costate stays between 1091 and 5997, above $C-\Pmax=-1100$, as Proposition~\ref{prop:H} guarantees, so the solution is a global optimum (Corollary~\ref{cor:nec-suff}). The constant Hamiltonian is $h=88{,}647$, and the feedback form \eqref{eq:feedback} reproduces the profit to within $10^{-8}$.

The market reaches its inflection level $\xI=1076.9$ million units at $\hat t=32.6$ quarters. After $\hat t$ the costate starts to rise again, as Theorem~\ref{thm:unimodal} predicts, but it stays below the ceiling threshold of 1281 until $T$, so the price remains at the ceiling. The calibrated policy is therefore the regime sequence floor, rising price, ceiling of Corollary~\ref{cor:regimes}, with an empty falling phase. This is a penetration strategy: low prices while word of mouth is most valuable, then higher prices as the market fills, in line with \citet{RobinsonLakhani1975} and \citet{DolanJeuland1981}, with the band determining where the price starts and where it stops.

Table~\ref{tab:policies} compares the optimal policy with simple benchmark policies, whose profits are computed exactly from the closed form \eqref{eq:closed} on each constant-price phase. Switching times of the two-phase policies are chosen to maximize profit subject to the target.

\begin{table}[t]
\caption{Total profit and final cumulative sales of price policies in the calibrated case. The last policy violates the target and is reported for reference only}\label{tab:policies}
\begin{tabular*}{\textwidth}{@{\extracolsep\fill}lrrcr}
\toprule
Policy & Profit $J$ & $x(T)$ & Meets & Profit relative \\
 & (US\$ billion) & (million units) & target & to optimum \\
\midrule
Optimal (floor, rising, ceiling) & 882.5 & 1135.5 & yes & 100.0\% \\
Best constant price, $\bar P=1143$ US\$ & 805.2 & 1135.5 & yes & 91.2\% \\
$\Pmin$ until quarter 19.2, then $\Pmax$ & 880.7 & 1135.5 & yes & 99.8\% \\
$\Pmax$ until quarter 14.8, then $\Pmin$ & 686.4 & 1135.5 & yes & 77.8\% \\
$\Pmin$ throughout & 626.5 & 1304.2 & yes & 71.0\% \\
$\Pmax$ throughout & 948.8 & 913.8 & no & 107.5\% \\
\botrule
\end{tabular*}
\footnotetext{Prices and switching times are rounded for presentation. Profits and terminal sales are computed at full precision ($\bar P=1142.6094$ US\$, switching time 19.2134 for the floor-then-ceiling policy).}
\end{table}

The dynamic policy earns 9.6\% more than the best feasible constant price, which meets the target with the same terminal sales. Most of this gain comes from the \emph{order} of the prices: the best two-price policy, the floor until quarter 19.2 and then the ceiling, already earns 99.8\% of the optimum, so the interior arc adds only 0.2\%. In practice, a single price increase reproduces the optimal policy closely. The reverse order, a skimming policy that starts at the ceiling and cuts the price to the floor before the inflection point, meets the target with 22\% less profit. By Corollary~\ref{cor:regimes}(a) such a policy is never optimal, because the cut occurs at quarter 14.8, long before $\hat t=32.6$. Charging the ceiling throughout would earn more, but it misses the target by 222 million units.

\subsection{The penetration target}\label{sec:num-eta}

\begin{figure}[t]
\centering
\includegraphics[width=0.95\textwidth]{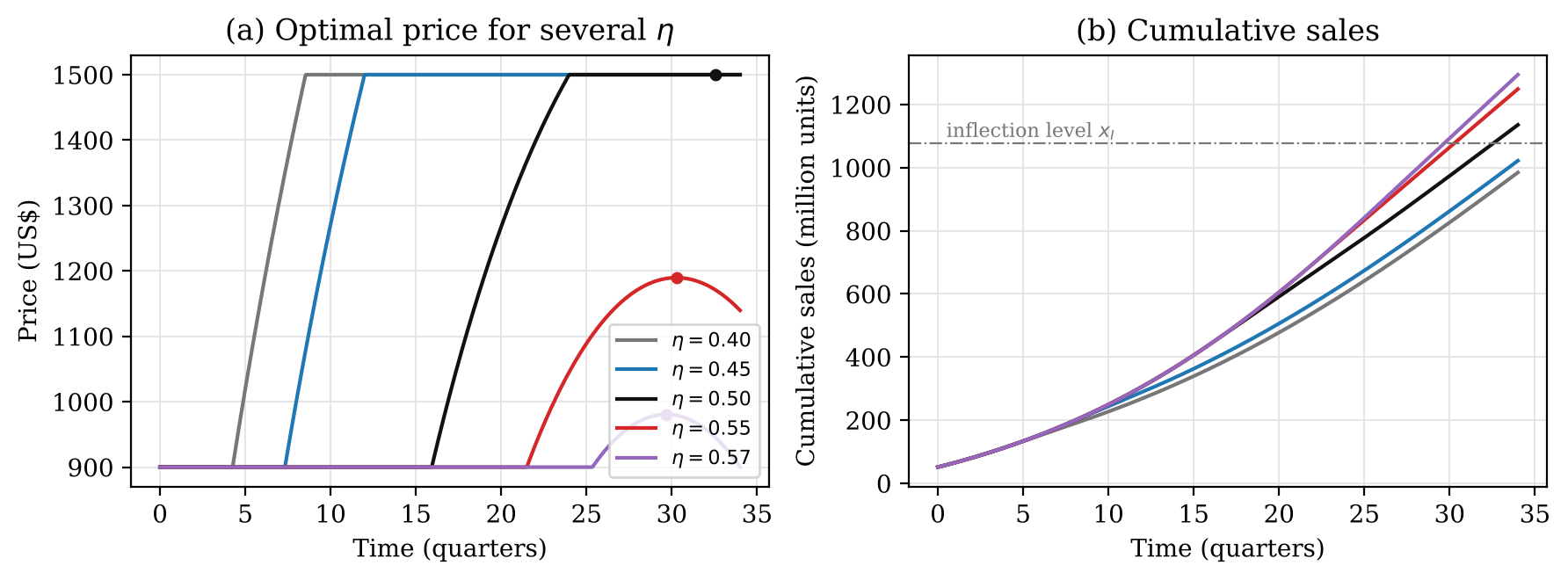}
\caption{Optimal price (a) and cumulative sales (b) for several penetration targets $\eta$. Dots in (a) mark the time $\hat t$ at which cumulative sales reach the inflection level $\xI$ (dash-dotted line in (b)); for $\eta\ge0.52$ the price peaks exactly there, as Theorem~\ref{thm:unimodal} predicts}\label{fig:eta}
\end{figure}

Table~\ref{tab:eta} and Fig.~\ref{fig:eta} show how the optimal policy depends on the required penetration $\eta$. Without a target, the profit-maximizing policy reaches $x(T)=984.7$ million units, that is $0.434N$, with profit 963.4 US\$ billion; any $\eta\le0.434$ is therefore slack and leaves the policy unchanged. By Proposition~\ref{prop:feas}, the largest feasible target is $\eta=x(T;\Pmin)/N=0.574$.

\begin{table}[t]
\caption{Effect of the penetration target $\eta$ (all other parameters as in Table~\ref{tab:params}). ``Cost'' is the profit lost relative to the policy without a target (963.4 US\$ billion); ``gain'' is the profit gain of the optimal policy over the best feasible constant price $\bar P$. Phases: F floor, R rising interior price, C ceiling, D declining interior price (times in quarters)}\label{tab:eta}
\footnotesize
\begin{tabular*}{\textwidth}{@{\extracolsep\fill}lrrrrll}
\toprule
$\eta$ & $J$ (US\$ bn) & Cost & $\lambda(T)$ & $\hat t$ & Phases & $\bar P$ / gain \\
\midrule
0.40 & 963.4 & 0.0\% & 0 & -- & F~0--4.3, R~4.3--8.5, C~8.5--34 & 1500 / 1.5\% \\
0.45 & 958.8 & 0.5\% & 248 & -- & F~0--7.3, R~7.3--12.0, C~12.0--34 & 1318 / 7.6\% \\
0.50 & 882.5 & 8.4\% & 1096 & 32.6 & F~0--15.9, R~15.9--24.0, C~24.0--34 & 1143 / 9.6\% \\
0.52 & 826.4 & 14.2\% & 1347 & 31.5 & F~0--18.3, R~18.3--31.5, D~31.5--34 & 1076 / 8.3\% \\
0.55 & 724.9 & 24.8\% & 1641 & 30.3 & F~0--21.5, R~21.5--30.3, D~30.3--34 & 978 / 4.8\% \\
0.57 & 645.1 & 33.0\% & 1880.7 & 29.7 & F~0--25.3, R~25.3--29.7, D~29.7--34 & 914 / 1.0\% \\
\botrule
\end{tabular*}
\end{table}

The results illustrate Theorem~\ref{thm:unimodal} and Corollary~\ref{cor:regimes} directly. For $\eta\le0.45$ the market does not reach its inflection level within the horizon ($x(T)<\xI$), so the optimal price is nondecreasing throughout. Even when the target is slack ($\eta=0.40$), the firm starts at the floor for 4.3 quarters: the penetration phase is driven by word of mouth, not by the target, and the ceiling-throughout condition of Corollary~\ref{cor:ceiling} fails because the early costate is large. For $\eta\ge0.52$ the price never reaches the ceiling; it rises to a peak and then falls, and the peak occurs exactly at $\hat t$, when cumulative sales cross $\xI$. For $\eta=0.57$ the terminal costate, $\lambda(T)=1880.7$, approaches the floor threshold $1/\gamma+C-\Pmin=1881.0$, and the price declines to 900.3 US\$ at $T$, just above the floor; this is close to the end-of-life clearance of Proposition~\ref{prop:end}(iii).

The cost of the target rises steeply with $\eta$: a 45\% target costs 0.5\% of the profit, a 50\% target 8.4\% and a 57\% target 33\%. The gain of dynamic over constant pricing is largest for intermediate targets. When the target is slack, the best constant price is the ceiling, and dynamic pricing only adds the short penetration phase; when the target is close to its feasibility limit, every feasible policy must stay close to the floor, and there is little room left for timing.

\subsection{The price sensitivity}\label{sec:num-gamma}

Because $\gamma$ is calibrated, we solve the problem for a range of values (Table~\ref{tab:gamma}). By Proposition~\ref{prop:feas}, the target is feasible if and only if $T_\eta(\Pmin)\le T$, which gives the closed-form threshold
\[
\bar\gamma=-\frac{1}{\Pmin}\ln\!\left(\frac{\ln\bigl[K(\alpha+\eta\beta)/(\beta(1-\eta))\bigr]}{(\alpha+\beta)T}\right)=0.000533\ \text{per US\$},
\]
at which the elasticity at the floor is $-0.48$. For $\gamma>\bar\gamma$ no price path in the band can sell half of the market within 34 quarters. For example, with $\gamma=0.0012$ the floor price needs $T_\eta(\Pmin)=62.0$ quarters to reach the target.

\begin{table}[t]
\caption{Sensitivity to the price coefficient $\gamma$ (all other parameters as in Table~\ref{tab:params}). $\zeta=-\gamma u$ is the price elasticity on the band $[900,1500]$. The target is infeasible for $\gamma>\bar\gamma=0.000533$. Phases: F floor, R rising interior price, C ceiling, D declining interior price (times in quarters)}\label{tab:gamma}
\footnotesize\setlength{\tabcolsep}{3pt}
\begin{tabular*}{\textwidth}{@{\extracolsep\fill}llrrcll}
\toprule
$\gamma$ & $\zeta$ on band & $T_\eta(\Pmin)$ & $J$ (US\$ bn) & Binds & Phases & $\bar P$ / gain \\
\midrule
0.00020 & $-0.18$ to $-0.30$ & 25.2 & 1526.4 & no & C~0--34 & 1500 / 0\% \\
0.00030 & $-0.27$ to $-0.45$ & 27.6 & 1247.0 & no & F~0--0.5, R~0.5--2.9, C~2.9--34 & 1500 / 0.1\% \\
0.00042 & $-0.38$ to $-0.63$ & 30.7 & 882.5 & yes & F~0--15.9, R~15.9--24.0, C~24.0--34 & 1143 / 9.6\% \\
0.00050 & $-0.45$ to $-0.75$ & 33.0 & 631.9 & yes & F~0--22.7, R~22.7--32.6, D~32.6--34 & 960 / 4.1\% \\
0.00053 & $-0.48$ to $-0.79$ & 33.9 & 550.8 & yes & F~0--28.6, R~28.6--32.7, D~32.7--34 & 905 / 0.5\% \\
\botrule
\end{tabular*}
\end{table}

The structure of the optimal policy changes with $\gamma$ as follows. For low sensitivity ($\gamma=0.0002$), $T=34>T_\eta(\Pmax)=28.4$, the target is slack at every admissible price, and the conditions of Corollary~\ref{cor:ceiling} hold: charging the ceiling for the whole life cycle is optimal. As $\gamma$ rises, a penetration phase at the floor appears and lengthens, the target starts to bind, and for $\gamma\ge0.0005$ the market passes its inflection level while the price is still interior, so the price peaks at $\hat t$ and then falls. Profit falls steeply with $\gamma$, and the value of dynamic pricing over the best constant price is largest at intermediate sensitivities. The conclusions that the optimal policy is penetration-type and unimodal, and that a skimming policy with an early price cut is suboptimal, hold for every tested value; the length of each phase and the profit level do not, and they should be read as conditional on the calibrated $\gamma$.

\subsection{Sensitivity to innovation and imitation}\label{sec:num-diff}

\begin{figure}[t]
\centering
\includegraphics[width=0.95\textwidth]{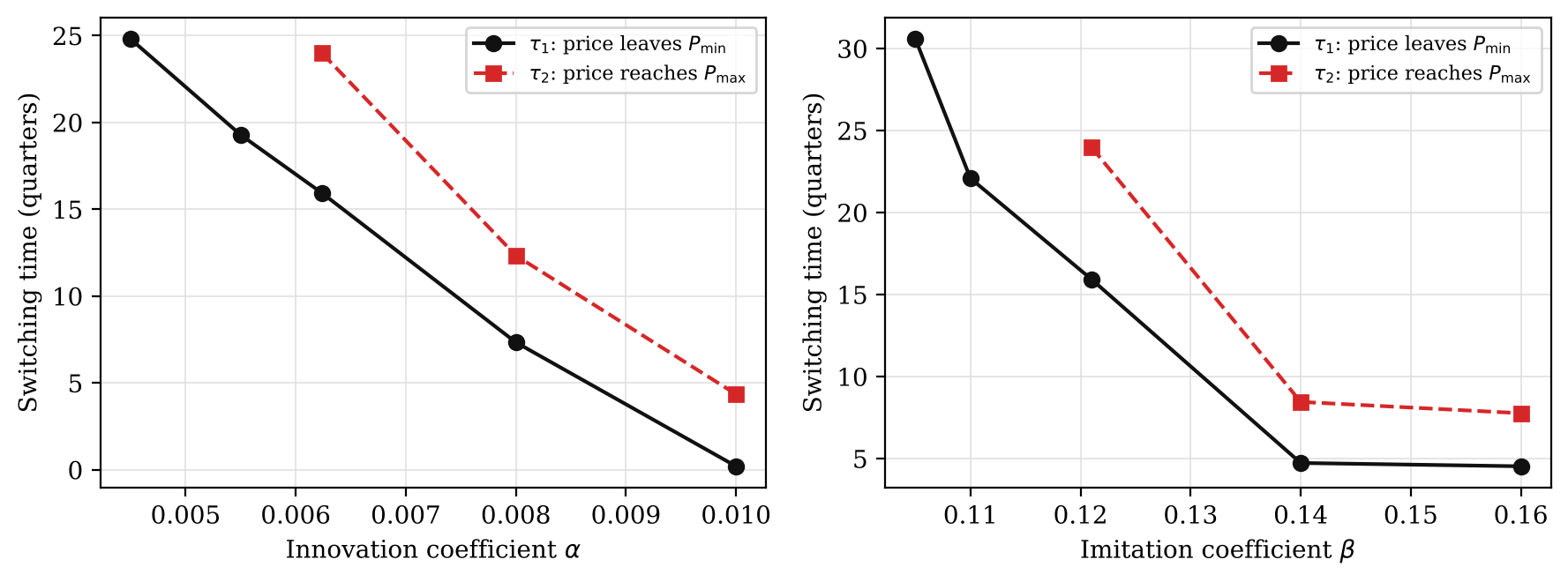}
\caption{Switching times as functions of the innovation coefficient $\alpha$ (left) and the imitation coefficient $\beta$ (right), other parameters as in Table~\ref{tab:params}. Circles: $\tau_1$, the time the price leaves $\Pmin$. Squares: $\tau_2$, the time the price reaches $\Pmax$ (absent when the price never reaches the ceiling)}\label{fig:switch}
\end{figure}

We vary $\alpha$ and $\beta$ around Table~\ref{tab:params} (Table~\ref{tab:diff}, Fig.~\ref{fig:switch}). Let $\tau_1$ be the time at which the price leaves the floor, $\tau_2$ the time at which it reaches the ceiling, and $x_1=x^*(\tau_1)$ the quantity sold at the floor. The target is infeasible for $\alpha\le0.004$ ($T_\eta(\Pmin)=34.2$) and for $\beta\le0.10$ ($T_\eta(\Pmin)=35.2$).

\begin{table}[t]
\caption{Sensitivity to the diffusion coefficients (all other parameters as in Table~\ref{tab:params}); ``--'' means that the price does not reach the ceiling; $^{b}$ the target binds. Phases: F floor, R rising interior price, C ceiling, D declining interior price (times in quarters)}\label{tab:diff}
\footnotesize\setlength{\tabcolsep}{3pt}
\begin{tabular*}{\textwidth}{@{\extracolsep\fill}lrrrrrl}
\toprule
Case & $\tau_1$ & $\tau_2$ & $x_1$ & $x(T)$ & $J$ (US\$ bn) & Phases \\
\midrule
$\alpha=0.0045$ & 24.8 & -- & 717.3 & 1135.5$^{b}$ & 617.7 & F~0--24.8, R~24.8--33.1, D~33.1--34 \\
$\alpha=0.0055$ & 19.3 & -- & 538.3 & 1135.5$^{b}$ & 781.5 & F~0--19.3, R~19.3--32.7, D~32.7--34 \\
$\alpha=0.00624$ (ref.) & 15.9 & 24.0 & 439.8 & 1135.5$^{b}$ & 882.5 & F~0--15.9, R~15.9--24.0, C~24.0--34 \\
$\alpha=0.008$ & 7.3 & 12.3 & 207.9 & 1135.5$^{b}$ & 1061.1 & F~0--7.3, R~7.3--12.3, C~12.3--34 \\
$\alpha=0.010$ & 0.2 & 4.4 & 55.1 & 1154.8 & 1188.5 & F~0--0.2, R~0.2--4.4, C~4.4--34 \\
$\beta=0.105$ & 30.6 & -- & 979.6 & 1135.5$^{b}$ & 543.6 & F~0--30.6, R~30.6--32.5, D~32.5--34 \\
$\beta=0.11$ & 22.1 & -- & 639.8 & 1135.5$^{b}$ & 659.2 & F~0--22.1, R~22.1--32.4, D~32.4--34 \\
$\beta=0.14$ & 4.7 & 8.5 & 134.5 & 1151.8 & 1138.2 & F~0--4.7, R~4.7--8.5, C~8.5--34 \\
$\beta=0.16$ & 4.5 & 7.8 & 136.6 & 1322.6 & 1326.0 & F~0--4.5, R~4.5--7.8, C~7.8--34 \\
\botrule
\end{tabular*}
\end{table}

The following regularities hold for the tested values; they are numerical observations, not general results, because the switching times depend on the costate and Proposition~\ref{prop:cs} applies only to a fixed price path. Both switching times fall as either coefficient rises: a faster-diffusing market leaves the floor earlier and, when it reaches the ceiling, reaches it earlier. When diffusion is slow, the target binds with a large terminal costate, and the price peaks below the ceiling at $\hat t$ and then falls. The quantity sold at the floor, $x_1$, falls as $\alpha$ rises, and falls as $\beta$ rises up to $\beta=0.14$, after which it is almost unchanged. Optimal profit rises with both coefficients, and the target stops binding for the highest values ($\alpha=0.010$, $\beta\ge0.14$). Imitation has the stronger effect: raising $\beta$ by 16\% (from 0.121 to 0.14) raises profit by 29\%, while raising $\alpha$ by 28\% (from 0.00624 to 0.008) raises it by 20\%.

\subsection{The cost of the ceiling and of the target}\label{sec:num-cap}

\begin{figure}[t]
\centering
\includegraphics[width=0.62\textwidth]{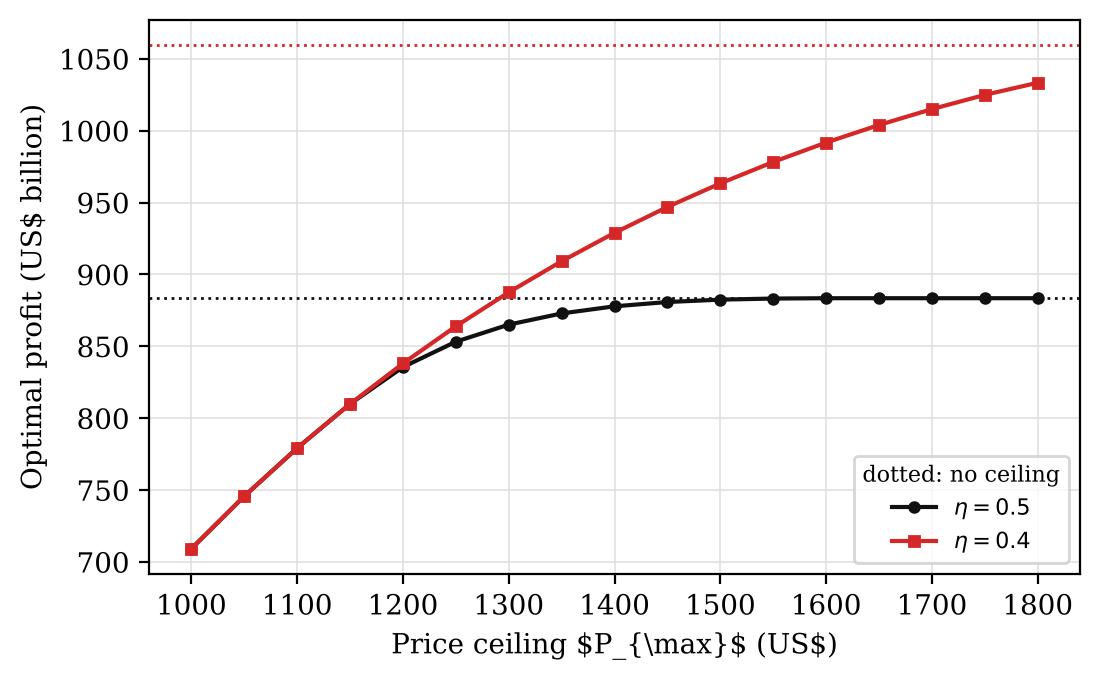}
\caption{Optimal profit as a function of the price ceiling $\Pmax$ for $\eta=0.5$ (circles) and $\eta=0.40$ (squares). Dotted lines: profit without a ceiling}\label{fig:cap}
\end{figure}

Table~\ref{tab:cap} and Fig.~\ref{fig:cap} show the optimal profit as a function of the ceiling, with the target of Table~\ref{tab:params} ($\eta=0.5$) and with a slack target ($\eta=0.40$).

\begin{table}[t]
\caption{Effect of the ceiling $\Pmax$ for the target of Table~\ref{tab:params} ($\eta=0.5$) and for a lower target ($\eta=0.40$). ``Lost'' is the profit lost relative to the optimal policy without a ceiling. Phases: F floor, R rising interior price, C ceiling, D declining interior price (times in quarters)}\label{tab:cap}
\footnotesize
\begin{tabular*}{\textwidth}{@{\extracolsep\fill}lrrrcl}
\toprule
$\Pmax$ (US\$) & $J$ (US\$ bn) & Lost & $x(T)$ & Target binds & Phases \\
\midrule
\multicolumn{6}{l}{\emph{Target $\eta=0.5$}} \\
1100 & 779.2 & 11.80\% & 1168.0 & no & F~0--0.3, R~0.3--1.5, C~1.5--34 \\
1200 & 835.6 & 5.42\% & 1135.5 & yes & F~0--5.2, R~5.2--7.2, C~7.2--34 \\
1300 & 865.1 & 2.08\% & 1135.5 & yes & F~0--11.2, R~11.2--14.5, C~14.5--34 \\
1400 & 877.9 & 0.64\% & 1135.5 & yes & F~0--14.3, R~14.3--19.6, C~19.6--34 \\
1500 & 882.5 & 0.11\% & 1135.5 & yes & F~0--15.9, R~15.9--24.0, C~24.0--34 \\
1600 & 883.5 & 0.00\% & 1135.5 & yes & F~0--16.6, R~16.6--29.6, C~29.6--34 \\
none & 883.5 & -- & 1135.5 & yes & F~0--16.7, R~16.7--32.5, D~32.5--34 \\
\multicolumn{6}{l}{\emph{Target $\eta=0.40$}} \\
1100 & 779.2 & 26.46\% & 1168.0 & no & F~0--0.3, R~0.3--1.5, C~1.5--34 \\
1300 & 887.6 & 16.23\% & 1064.8 & no & F~0--2.7, R~2.7--5.3, C~5.3--34 \\
1500 & 963.4 & 9.07\% & 984.7 & no & F~0--4.3, R~4.3--8.5, C~8.5--34 \\
none & 1059.5 & -- & 908.4 & yes & F~0--10.2, R~10.2--34 \\
\botrule
\end{tabular*}
\end{table}

How much the ceiling costs depends on whether the penetration target binds. With $\eta=0.5$ the target already holds prices down, and the ceiling of 1500 US\$ costs only 0.11\% of the profit; a ceiling of 1600 US\$ or more costs nothing measurable. Without a ceiling, the optimal price rises to a peak of 1617 US\$, reached at $\hat t=32.5$ when cumulative sales cross $\xI$, and then declines slightly until $T$, which is again the shape predicted by Theorem~\ref{thm:unimodal}. Tighter ceilings cost more at an increasing rate (0.64\% at 1400 US\$, 2.1\% at 1300 US\$, 5.4\% at 1200 US\$) and shorten the floor phase, because the firm has less to gain from building demand that it cannot later price. At 1100 US\$ the target stops binding and the firm sells 32.5 million units more than required.

With the lower target $\eta=0.40$ the situation is reversed. Without a ceiling the firm would raise its price continuously up to 2375 US\$ and stop at the target, so the ceiling of 1500 US\$ costs 9.1\% of the profit while raising final adoption by 8.4\% (from 908.4 to 984.7 million units). In the calibrated market the costly constraint is therefore the penetration target (8.4\% of the profit, Table~\ref{tab:eta}), not the price ceiling; when the target is lower, the ceiling becomes the binding and costly constraint.

\section{Managerial and policy implications}\label{sec:impl}

The results have several implications for firms that face price restrictions and adoption commitments. They are limited to a monopolist with constant diffusion and price-response parameters.

By Theorem~\ref{thm:unimodal}, the optimal price can only move up while cumulative sales are below the Bass inflection level $\xI=N(\beta-\alpha)/(2\beta)$, and only down afterwards. A price cut before the inflection level is reached is therefore never optimal, whereas a later decline, possibly back to the floor, can be. In the calibrated case a skimming policy that cuts the price at quarter 14.8 loses 22\% of the profit.

Whether the ceiling can be charged for the whole life cycle depends on the horizon. When the target is slack at the ceiling ($T>T_\eta(\Pmax)$) and the price response is weak, pricing at the ceiling throughout is optimal, and Corollary~\ref{cor:ceiling} gives a test that needs only one backward integration of \eqref{eq:adj}. When $T<T_\eta(\Pmax)$, as in the calibrated case, the price must leave the ceiling at some point, and the optimal policy starts with a penetration phase. In that case a single price increase from the floor to the ceiling earns 99.8\% of the optimal profit and 9.4\% more than the best constant price, so the timing of the increase matters more than the shape of the interior arc.

The profit cost of a penetration requirement rises steeply with $\eta$, from 0.5\% at $\eta=0.45$ to 8\% at $\eta=0.5$ and 33\% at $\eta=0.57$. Firms that accept adoption commitments, and regulators that impose them, can compute this cost from Proposition~\ref{prop:feas} and a single solution of (OCP). In the tested markets, stronger innovation or imitation shortens the floor phase and lets the firm reach the ceiling earlier, and imitation has the stronger effect on profit.

For regulators, a ceiling of 1500 US\$ costs the firm very little profit in the calibrated market, because the penetration target already holds prices down. Tighter ceilings cost more profit, raise adoption and shorten the penetration phase. The model quantifies this trade-off for a given band; it does not measure consumer welfare, which would require a model of consumer surplus.

\section{Conclusion}\label{sec:concl}

We studied the pricing of a new product whose sales follow the Bass model when the price must stay inside a band and the firm must sell at least $\eta N$ units by the end of the life cycle. The two constraints together determine when the price changes and how much profit the firm gives up, but they do not destroy the structure of the problem. Because the Hamiltonian is constant along extremals, the necessary conditions are sufficient and the optimal price is an explicit function of cumulative sales, fixed by one scalar equation. The price is nondecreasing until cumulative sales reach the Bass inflection level and nonincreasing afterwards, for every band and every feasible target, so a price cut before the inflection point is never optimal.

In the iPhone illustration the ceiling cannot be charged throughout without missing a 50\% penetration target. The optimal policy stays at the floor for 16 quarters, reaches the ceiling by quarter 24 and earns 9.6\% more than the best feasible constant price; a single price increase captures almost all of this gain. The target costs 8.4\% of the profit and the ceiling much less. These magnitudes depend on the calibrated price coefficient and on a counterfactual band, while the structural results do not.

The model assumes a single monopolist, constant diffusion and price-response parameters, no discounting, and a band and a target that do not change over the life cycle. Relaxing these assumptions leads to competition under a common band, for instance through differential games; to time-varying regulation; to discounting, under which the Hamiltonian is no longer constant and the price peak may occur earlier (Remark~\ref{rem:disc}); to stochastic demand with learning of the diffusion parameters; to repeat purchases and product generations; and to a consumer-welfare criterion under which the regulator's choice of band and target could itself be optimized.

\backmatter

\bmhead{Acknowledgements} Not applicable.

\section*{Declarations}

\begin{itemize}
\item Funding: no funding was received for this research.
\item Competing interests: the authors have no competing interests to declare that are relevant to the content of this article.
\item Ethics approval and consent to participate: not applicable.
\item Consent for publication: not applicable.
\item Data availability: the iPhone quarterly unit sales and net sales are taken from Apple Inc.'s Forms 10-Q and 10-K filed with the U.S. Securities and Exchange Commission (EDGAR, CIK 0000320193), as compiled at \url{https://datahub.io/core/apple-iphone-sales}; the average selling price is net sales divided by units. The cleaned data are included in the code repository below.
\item Code availability: the code that reproduces every number, table and figure in this paper is openly available at \url{https://github.com/achrafbouhmady/optimal-pricing-regulated-markets}.
\item Author contributions: A.~Bouhmady, N.~Raissi and M.~Serhani developed the model and the optimal control results. A.~Bouhmady collected the data. A.~Bouhmady, M.~Serhani and N.~Raissi produced the numerical results, and M.~Serhani, A.~Bouhmady and N.~Raissi carried out the sensitivity analysis and interpreted the results. A.~Bouhmady, N.~Raissi and M.~Serhani prepared the draft manuscript. All authors reviewed the results and approved the final version of the manuscript.
\end{itemize}

\bibliography{references}

\end{document}